\documentclass[11pt]{amsart}

\usepackage{amsmath,amssymb,amsthm,mathtools}
\usepackage{booktabs}
\usepackage{tikz}
\usetikzlibrary{arrows.meta,positioning,calc}
\usepackage{graphicx}
\usepackage[colorlinks=true,linkcolor=blue,citecolor=blue,urlcolor=blue]{hyperref}
\usepackage{url}

\theoremstyle{plain}
\newtheorem{theorem}{Theorem}[section]
\newtheorem{lemma}[theorem]{Lemma}
\newtheorem{proposition}[theorem]{Proposition}
\newtheorem{corollary}[theorem]{Corollary}

\theoremstyle{definition}
\newtheorem{definition}[theorem]{Definition}

\theoremstyle{remark}
\newtheorem{remark}[theorem]{Remark}

\newcommand{\C}{\mathbb{C}}

\newcommand{\Z}{\mathbb{Z}}
\DeclareMathOperator{\ord}{ord}
\DeclareMathOperator{\divi}{div}
\DeclareMathOperator{\NF}{NF}
\DeclareMathOperator{\Rea}{Re}

\DeclareMathOperator{\Log}{Log}
\newcommand{\abs}[1]{\lvert #1\rvert}

\title[Two proofs of Rouch\'e's theorem]{Rouch\'e's theorem for meromorphic functions:
two proofs and a pointwise caveat}
\author{Marco C. Mandap}
\address{Mathematics Department, College of Science, Bulacan State University,
City of Malolos, Bulacan 3000, Philippines}
\email{marco.mandap@bulsu.edu.ph}
\date{10 December 2026}

\begin{document}

\begin{abstract}
Rouch\'e's theorem is usually stated for holomorphic functions: if $\abs{g}<\abs{f}$ on
the boundary of a disk, then $f$ and $f+g$ have the same number of zeros inside.  We give
two complete proofs of the meromorphic zero-count form, in which $f$ may have poles
inside the disk and $g$ is analytic, and in which the conclusion is the equality of the
positive parts of the divisors.  The first proof uses a homotopy of contour integrals and
a contour--divisor bridge; the second uses a principal logarithm and the argument
principle.  Both reduce the meromorphic case to the analytic one by clearing the poles
with an explicit polynomial.  We then explain a pointwise caveat: the boundary inequality
is a statement about values, while the divisor is germ-determined, and the naive
pointwise formulation is false without a normal-form hypothesis.  An elementary
counterexample isolates the mechanism.  We close with a survey of the argument principle
and related Rouch\'e-type theorems.
\end{abstract}

\maketitle
\vspace{-2pt}

\section{Introduction}

Rouch\'e's theorem is one of the standard comparison principles of one-variable complex
analysis.  In its usual form, if $f$ and $g$ are holomorphic on a disk and
$\abs{g(z)}<\abs{f(z)}$ on the boundary circle, then $f$ and $f+g$ have the same number
of zeros in the disk, counted with multiplicity.  The theorem was stated by Rouch\'e in
1862 \cite{rouche1862}; the modern proof is an application of the argument principle,
which goes back to Cauchy and is treated in every complex-analysis textbook
\cite{conway1978,ahlfors1979,rudin1987,titchmarsh1939}.

The theorem is often stated only for holomorphic functions, but the argument extends to
meromorphic $f$ and analytic $g$.  Since $g$ is analytic, $f$ and $f+g$ have the same
poles, so the pole contributions cancel and the zero counts agree.  The natural
bookkeeping is the divisor: the positive part of the divisor counts the zeros with
multiplicity, the negative part records the poles, and the zero count is the sum of the
positive part.  In this form the theorem is a statement about divisors rather than about
pointwise values.

This paper has three goals.  First, it gives two complete and self-contained proofs of
the meromorphic zero-count form.  The first proof uses a homotopy of contour integrals, a
contour--divisor bridge, and a pole-clearing polynomial.  The second uses a principal
logarithm, the analytic argument principle, and the same pole-clearing construction.  The
two proofs are genuinely different in the step that converts the boundary inequality into
a zero-count equality; they share the reduction of the meromorphic case to the analytic
one.

Second, the paper isolates a pointwise caveat.  The hypothesis $\abs{g(z)}<\abs{f(z)}$ is
a statement about the values of a chosen representative of $f$, while the divisor is
determined by the germ.  If $f$ is meromorphic merely as a germ and its values at isolated
points are chosen arbitrarily, the pointwise statement can fail.  We give an elementary
counterexample and explain why a normal-form hypothesis---one that pins down the value at
a pole and keeps the value at a zero consistent with the germ---is exactly what the
pointwise formulation needs.  In the usual germ-based formulation of complex analysis the
issue does not arise; it is nevertheless worth isolating, because the two readings of a
meromorphic function are easy to conflate.

Third, the paper places the result in the larger family of Rouch\'e-type theorems.  The
argument principle is the general zero--pole count; Rouch\'e's theorem is a corollary.
There are analogues for holomorphic mappings in several variables, for operator-valued
analytic functions, for matrix polynomials, for harmonic and quasiregular mappings, for
non-Archimedean analysis, for Riemann surfaces, and applications in control theory,
statistical mechanics, and numerical homotopy.  Section~\ref{sec:related} gives a
selective survey with references.

\paragraph{Organization.}  Section~\ref{sec:statement} fixes notation, defines the divisor
and normal form, and states the theorem.  Section~\ref{sec:proofA} gives the
homotopy/contour--divisor proof, including the pole-clearing construction.
Section~\ref{sec:proofB} gives the principal-log/argument-principle proof.
Section~\ref{sec:caveat} presents the pointwise caveat and the counterexample.
Section~\ref{sec:comparison} compares the two proofs.  Section~\ref{sec:related} surveys
related results.  Section~\ref{sec:conclusion} concludes.

\section{The statement}\label{sec:statement}

Throughout, $R>0$, $B_R=\{z\in\C:\abs{z}\le R\}$, and $C_R=\{z\in\C:\abs{z}=R\}$ with
the counterclockwise orientation.  A function is \emph{holomorphic on a neighbourhood of
$B_R$} if it is holomorphic on some open set containing $B_R$.

\subsection{Orders, divisors, and normal form}

Let $f$ be meromorphic on a neighbourhood of $B_R$ and not identically zero.  For
$z\in B_R$, let $\ord_z(f)\in\Z$ be the order of the germ of $f$ at $z$: a zero of
multiplicity $m$ has order $m$, a pole of order $m$ has order $-m$, and a point where $f$
is analytic and nonzero has order $0$.  The \emph{divisor of $f$ on $B_R$} is
\begin{equation}\label{eq:divisor}
  \divi_f^{B_R}(z)=
  \begin{cases}
    \ord_z(f), & z\in B_R,\\
    0, & z\notin B_R.
  \end{cases}
\end{equation}
The support of $\divi_f^{B_R}$ is finite.  The zeros and poles of a nonzero meromorphic
function are isolated, and an infinite subset of the compact set $B_R$ would have an
accumulation point in $B_R$; at an interior accumulation point the identity theorem would
force $f\equiv0$ on the connected neighbourhood, and at a boundary accumulation point
continuity of $f$ at a regular boundary point would contradict the isolation.

The \emph{positive} and \emph{negative parts} of the divisor are
\begin{equation}\label{eq:parts}
  \divi_f^{+}(z)=\max\bigl(0,\divi_f^{B_R}(z)\bigr),
  \qquad
  \divi_f^{-}(z)=\min\bigl(0,\divi_f^{B_R}(z)\bigr),
\end{equation}
so that $\divi_f^{B_R}=\divi_f^{+}+\divi_f^{-}$.  The positive part counts the zeros with
multiplicity and ignores the poles; the negative part records the poles.

\begin{definition}[Normal form]\label{def:normal-form}
Let $U\subseteq\C$ be open.  A meromorphic function $f$ on $U$ is in \emph{normal form}
on $U$ if for every $z\in U$ either $f$ is analytic at $z$, or $f$ has a pole at $z$ and
$f(z)=0$.
\end{definition}

Normal form pins down the value at an exceptional point.  At a pole, the value is $0$; at
a zero, the value is $0$ because the function is analytic there.  The condition is
automatic for functions given by formulas away from their poles, but it is not automatic
for a function whose values at isolated points have been modified.  Section~\ref{sec:caveat}
shows that the pointwise formulation of the theorem needs it.

\begin{theorem}[Rouch\'e, zero-count form]\label{thm:main}
Let $R>0$.  Let $f$ be meromorphic in normal form on $\C$, and let $g$ be analytic on
$\C$.  Assume that
\begin{equation}\label{eq:bound}
  \abs{g(z)}<\abs{f(z)}
  \qquad\text{for every } z\in C_R.
\end{equation}
Then
\begin{equation}\label{eq:conclusion}
  \sum_{z\in B_R}\max\bigl(0,\ord_z(f)\bigr)
  \;=\;
  \sum_{z\in B_R}\max\bigl(0,\ord_z(f+g)\bigr),
\end{equation}
and both sums are finite.
\end{theorem}

The positive part is essential: if the full divisor sum were used, both sides would equal
zeros minus poles, and the equality would still hold, but it would no longer be a
statement about zeros.  Since $g$ is analytic, $f$ and $f+g$ have the same poles with the
same orders; in divisor notation,
\begin{equation}\label{eq:negpart}
  \divi_{f+g}^{-}=\divi_f^{-}.
\end{equation}
Consequently, \eqref{eq:conclusion} is equivalent to the equality of the full divisor
sums
\begin{equation}\label{eq:full-divisor}
  \sum_{z\in B_R}\divi_f^{B_R}(z)
  =\sum_{z\in B_R}\divi_{f+g}^{B_R}(z).
\end{equation}
The positive-part form is the one that names the zero count directly.

\begin{figure}[htbp]
\centering
\begin{tikzpicture}[scale=0.9, every node/.style={font=\small}]
  \fill[gray!8] (0,0) circle (2.4);
  \draw[thick] (0,0) circle (2.4);
  \node at (0.9,-1.8) {$B_R$};
  \node at (1.95,1.85) {$C_R$};
  \node[align=center] at (0,2.85) {$\abs{g(z)}<\abs{f(z)}$ on $C_R$};
  \fill (0.9,0.4) circle (2.6pt);
  \node[above right] at (0.9,0.4) {$z_1$};
  \fill (-0.7,-0.6) circle (2.6pt);
  \node[below left] at (-0.7,-0.6) {$z_2$};
  \draw[thick] (-1.3,0.9) ++(-0.14,-0.14) -- ++(0.28,0.28);
  \draw[thick] (-1.3,0.9) ++(-0.14,0.14) -- ++(0.28,-0.28);
  \node[above left] at (-1.3,0.9) {$p_1$};
  \node[align=left, anchor=north west] at (-2.3,-2.95)
    {$\divi_f^{+}$: zeros (filled dots)\\
     $\divi_f^{-}$: poles (crosses)};
\end{tikzpicture}
\caption{The disk $B_R$, the boundary circle $C_R$, and the divisor of $f$.  Filled dots
are zeros (positive order) and crosses are poles (negative order).  The boundary
inequality is imposed on $C_R$; the positive part of the divisor counts the zeros with
multiplicity and discards the poles.}
\label{fig:disk}
\end{figure}
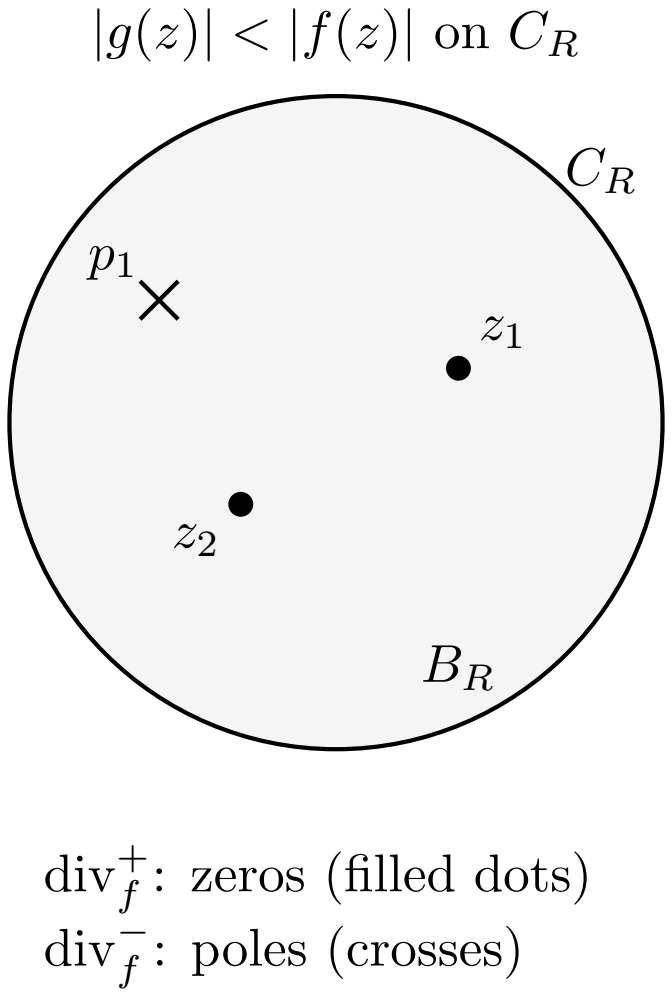

\section{First proof: homotopy and the contour--divisor bridge}\label{sec:proofA}

The first proof has three parts: an analytic disk theorem proved by a homotopy, a bridge
lemma identifying the logarithmic contour integral with the positive divisor, and a
pole-clearing construction reducing the meromorphic case to the analytic one.

\subsection{The analytic disk theorem}

\begin{theorem}[Analytic disk Rouch\'e theorem via homotopy]\label{thm:disk}
Let $R>0$, and let $F,G$ be holomorphic on a neighbourhood of $B_R$.  Assume that
\begin{equation}\label{eq:disk-bound}
  \abs{G(z)-F(z)}<\abs{F(z)}
  \qquad\text{for every } z\in C_R.
\end{equation}
Then
\begin{equation}\label{eq:disk-conclusion}
  \frac{1}{2\pi i}\oint_{C_R}\frac{F'(z)}{F(z)}\,dz
  \;=\;
  \frac{1}{2\pi i}\oint_{C_R}\frac{G'(z)}{G(z)}\,dz.
\end{equation}
\end{theorem}

\begin{proof}
For $t\in[0,1]$ define the linear homotopy
\begin{equation}\label{eq:homotopy}
  F_t(z)=F(z)+t\bigl(G(z)-F(z)\bigr).
\end{equation}
Each $F_t$ is holomorphic on a neighbourhood of $B_R$.  For $z\in C_R$, the reverse
triangle inequality gives
\begin{equation}\label{eq:lower-bound}
  \abs{F_t(z)}
  \ge \abs{F(z)}-t\abs{G(z)-F(z)}
  \ge \abs{F(z)}-\abs{G(z)-F(z)}.
\end{equation}
The function $z\mapsto\abs{F(z)}-\abs{G(z)-F(z)}$ is continuous and strictly positive on
the compact circle $C_R$, so it attains a minimum $m>0$.  Hence
\begin{equation}\label{eq:uniform-bound}
  \abs{F_t(z)}\ge m>0
  \qquad\text{for all } (t,z)\in[0,1]\times C_R.
\end{equation}
In particular, $F_t$ has no zeros on $C_R$, and the quotient
$(t,z)\mapsto(G(z)-F(z))/F_t(z)$ is continuous on $[0,1]\times C_R$ and holomorphic in
$z$ on a neighbourhood of $C_R$.

Define
\begin{equation}\label{eq:Nt}
  N(t)=\frac{1}{2\pi i}\oint_{C_R}\frac{F_t'(z)}{F_t(z)}\,dz.
\end{equation}
Differentiating under the integral sign with respect to $t$ is justified by the uniform
bound \eqref{eq:uniform-bound} and the compactness of $[0,1]\times C_R$.  Since
$\partial_tF_t=G-F$, we obtain
\begin{align}
  N'(t)
  &=\frac{1}{2\pi i}\oint_{C_R}
    \frac{(G'(z)-F'(z))F_t(z)-F_t'(z)(G(z)-F(z))}{F_t(z)^2}\,dz
    \label{eq:Nprime}\\
  &=\frac{1}{2\pi i}\oint_{C_R}
    \frac{d}{dz}\!\left(\frac{G(z)-F(z)}{F_t(z)}\right)dz
    \label{eq:Nprime-derivative}\\
  &=0. \label{eq:Nprime-zero}
\end{align}
The last equality holds because the integrand is the derivative of a function
holomorphic on a neighbourhood of the closed curve $C_R$; along the parametrisation
$\gamma(\theta)=Re^{i\theta}$, the integral of a derivative is the difference of the
values of a primitive at the endpoints, and $\gamma(0)=\gamma(2\pi)$.  Thus $N$ is
constant on $[0,1]$, and $N(0)=N(1)$.  Since $F_0=F$ and $F_1=G$, this is
\eqref{eq:disk-conclusion}.
\end{proof}

\begin{remark}\label{rem:disk}
The proof uses only the values of $F_t$ on the circle and the holomorphy of $F_t$ on a
neighbourhood of the circle.  It does not require $F_t$ to be zero-free inside the disk,
and it does not use the argument principle.  The quantity $N(t)$ is the winding number of
the closed curve $F_t\circ\gamma$ around $0$; the homotopy shows that this winding number
is locally constant, hence constant.
\end{remark}

\subsection{The contour--divisor bridge}

\begin{lemma}[Contour--divisor bridge]\label{lem:bridge}
Let $R>0$, let $H$ be holomorphic on a neighbourhood of $B_R$, and assume
\begin{equation}\label{eq:bridge-nonzero}
  H(z)\neq0
  \qquad\text{for every } z\in C_R.
\end{equation}
Then
\begin{equation}\label{eq:bridge}
  \frac{1}{2\pi i}\oint_{C_R}\frac{H'(z)}{H(z)}\,dz
  \;=\;
  \sum_{z\in B_R}\max\bigl(0,\ord_z(H)\bigr).
\end{equation}
\end{lemma}

\begin{proof}
The zeros of $H$ in $B_R$ are finite, by the compactness and identity argument of
Section~\ref{sec:statement}.  List them as $a_1,\dots,a_m$, with multiplicities
$d_j=\ord_{a_j}(H)\ge1$.  Each $a_j$ lies in the open disk, because $H$ is nonzero on
$C_R$.  Form the monic preparation polynomial
\begin{equation}\label{eq:preparation}
  P(z)=\prod_{j=1}^{m}(z-a_j)^{d_j}.
\end{equation}
Factoring out the local zero at each $a_j$ shows that $H/P$ has removable singularities
at the $a_j$.  Extending by continuity gives a function $u$, holomorphic and zero-free on
a neighbourhood of $B_R$, with $H=P\,u$.  On $C_R$,
\begin{equation}\label{eq:log-derivative}
  \frac{H'}{H}
  =\frac{P'}{P}+\frac{u'}{u}
  =\sum_{j=1}^{m}\frac{d_j}{z-a_j}+\frac{u'}{u}.
\end{equation}
Since $u$ is holomorphic and zero-free on a neighbourhood of $B_R$, the quotient $u'/u$
is holomorphic there; Cauchy's theorem gives
\begin{equation}\label{eq:u-integral}
  \oint_{C_R}\frac{u'(z)}{u(z)}\,dz=0.
\end{equation}
For each $j$, $\abs{a_j}<R$, so Cauchy's integral formula gives
\begin{equation}\label{eq:point-integral}
  \frac{1}{2\pi i}\oint_{C_R}\frac{dz}{z-a_j}=1.
\end{equation}
Combining \eqref{eq:log-derivative}, \eqref{eq:u-integral} and
\eqref{eq:point-integral} yields
\begin{equation}\label{eq:bridge-sum}
  \frac{1}{2\pi i}\oint_{C_R}\frac{H'(z)}{H(z)}\,dz
  =\sum_{j=1}^{m}d_j
  =\sum_{z\in B_R}\max\bigl(0,\ord_z(H)\bigr),
\end{equation}
which is \eqref{eq:bridge}.
\end{proof}

\begin{remark}\label{rem:bridge}
The lemma is the analytic case of the argument principle.  It is proved here by the
preparation polynomial rather than by the argument principle, so that the homotopy proof
of Theorem~\ref{thm:disk} and the bridge are independent of the winding-number theory.
The second proof below uses the argument principle directly.
\end{remark}

\subsection{Pole clearing and normal forms}\label{sec:pole-clearing}

We now reduce the meromorphic case to the analytic one.  Let $f$ be meromorphic in normal
form on $\C$, let $g$ be analytic on $\C$, and assume the boundary bound \eqref{eq:bound}.
Put
\begin{equation}\label{eq:D}
  D=\divi_f^{B_R},\qquad D^{-}=\min(D,0),\qquad D^{+}=\max(D,0),
\end{equation}
and let $\operatorname{supp}D^{-}$ be the finite set of poles of $f$ in $B_R$.  For
$a\in\operatorname{supp}D^{-}$, write $m_a=-D^{-}(a)>0$ for the pole order of $f$ at
$a$, and define the monic polynomial
\begin{equation}\label{eq:Q}
  Q(z)=\prod_{a\in\operatorname{supp}D^{-}}(z-a)^{m_a}.
\end{equation}

\begin{lemma}[The pole-clearing polynomial]\label{lem:Q}
The polynomial $Q$ is monic, its divisor on $B_R$ is
\begin{equation}\label{eq:Q-divisor}
  \divi_Q^{B_R}=-D^{-},
\end{equation}
and $Q(z)\neq0$ for every $z\in C_R$.
\end{lemma}

\begin{proof}
The polynomial $Q$ is monic by construction.  For each $a\in\operatorname{supp}D^{-}$,
the factor $(z-a)^{m_a}$ has a zero of order $m_a$ at $a$ and no other zeros, so the
divisor of $Q$ on $B_R$ is the sum of $m_a$ at the poles $a$ of $f$ in $B_R$, which is
$-D^{-}$.  The roots of $Q$ are the poles of $f$ in $B_R$, and these lie in the open disk
because $f$ is meromorphic on $\C$ and the boundary bound excludes poles on $C_R$ (see
Lemma~\ref{lem:boundary}).  Hence $Q$ has no zeros on the circle.
\end{proof}

\begin{lemma}[The boundary is pole-free and zero-free]\label{lem:boundary}
Under the hypotheses of Theorem~\ref{thm:main}, the functions $f$ and $f+g$ are
analytic and nonzero at every point of $C_R$.
\end{lemma}

\begin{proof}
Let $z\in C_R$.  If $f$ had a pole at $z$, then normal form would force $f(z)=0$, and the
bound \eqref{eq:bound} would give $\abs{g(z)}<0$, which is impossible.  If $f$ had a zero
at $z$, then $f(z)=0$, and \eqref{eq:bound} would again give $\abs{g(z)}<0$.  Hence $f$
is analytic and nonzero at $z$.  Since $g$ is analytic on $\C$, the sum $f+g$ is
analytic at $z$; moreover
\begin{equation}\label{eq:sum-lower}
  \abs{f(z)+g(z)}\ge\abs{f(z)}-\abs{g(z)}>0,
\end{equation}
so $f+g$ does not vanish at $z$ either.
\end{proof}

\begin{lemma}[Normal-form representatives]\label{lem:normal-forms}
Let $F=\NF_{B_R}(Qf)$ and $G=\NF_{B_R}(Q(f+g))$ be the normal-form representatives,
obtained by extending $Qf$ and $Q(f+g)$ across their removable singularities in $B_R$.
Then $F$ and $G$ are holomorphic on a neighbourhood of $B_R$, and
\begin{equation}\label{eq:div-FG}
  \divi_F^{B_R}=D^{+},
  \qquad
  \divi_G^{B_R}=(D')^{+},
\end{equation}
where $D'=\divi_{f+g}^{B_R}$.  Moreover,
\begin{equation}\label{eq:values-on-circle}
  F(z)=Q(z)f(z),
  \qquad
  G(z)=Q(z)(f(z)+g(z))
  \qquad\text{for every } z\in C_R.
\end{equation}
\end{lemma}

\begin{proof}
At a pole $a$ of $f$ of order $m_a$, the polynomial $Q$ has a zero of order $m_a$, so the
product $Qf$ has a removable singularity at $a$; the limit is nonzero because the leading
coefficients of $Q$ and $f$ at $a$ are nonzero.  At a zero of $f$ in $B_R$, the
polynomial $Q$ is analytic and nonzero, so $Qf$ has the same zero; at every other point
of $B_R$, $Qf$ is analytic.  Hence $Qf$ is meromorphic on $B_R$ with only removable
singularities, and its continuous extension is holomorphic on a neighbourhood of $B_R$.
The pointwise product $Qf$ may take the value $0$ at a pole $a$ of $f$, because normal
form gives $f(a)=0$ and $Q(a)=0$, while the removable limit is nonzero.  The normal-form
representative $F$ replaces the value at $a$ by the limit, so $F$ is holomorphic and
nonzero at $a$.

The divisor of $F$ is computed pointwise.  At a pole $a$ of $f$, the pole is cancelled
and $F(a)\neq0$, so $\ord_a(F)=0=D^{+}(a)$.  At a zero $a$ of $f$, $Q$ is nonzero and
$\ord_a(F)=\ord_a(f)=D(a)=D^{+}(a)$.  At every other point, both sides are zero.  This
proves the first identity in \eqref{eq:div-FG}.  The same argument applies to $f+g$;
since $g$ is analytic, $f$ and $f+g$ have the same poles with the same orders, so
$(D')^{-}=D^{-}$ and $\divi_G^{B_R}=(D')^{+}$.

Finally, on $C_R$ the functions $f$ and $f+g$ are analytic and nonzero by
Lemma~\ref{lem:boundary}, and $Q$ is nonzero by Lemma~\ref{lem:Q}.  The normal-form
correction only changes values at the poles of $f$, which lie in the open disk, so
\eqref{eq:values-on-circle} holds.
\end{proof}

\subsection{Assembly of the first proof}

\begin{theorem}[First proof of Theorem~\ref{thm:main}]\label{thm:proofA}
Under the hypotheses of Theorem~\ref{thm:main}, the equality \eqref{eq:conclusion}
holds.
\end{theorem}

\begin{proof}
Let $Q$, $F$ and $G$ be as in Section~\ref{sec:pole-clearing}.  By
Lemma~\ref{lem:normal-forms}, $F$ and $G$ are holomorphic on a neighbourhood of $B_R$,
and on the circle we have the pointwise identities \eqref{eq:values-on-circle}.  Since
$Q$ is nonzero on $C_R$, multiplying the boundary bound by $\abs{Q(z)}$ gives
\begin{equation}\label{eq:product-bound}
  \abs{G(z)-F(z)}
  =\abs{Q(z)g(z)}
  <\abs{Q(z)f(z)}
  =\abs{F(z)}
  \qquad\text{for every } z\in C_R.
\end{equation}
Theorem~\ref{thm:disk} therefore applies to $F$ and $G$, and yields
\begin{equation}\label{eq:disk-applied}
  \frac{1}{2\pi i}\oint_{C_R}\frac{F'(z)}{F(z)}\,dz
  =\frac{1}{2\pi i}\oint_{C_R}\frac{G'(z)}{G(z)}\,dz.
\end{equation}
Applying Lemma~\ref{lem:bridge} to $F$ and to $G$ gives
\begin{equation}\label{eq:bridge-applied}
  \frac{1}{2\pi i}\oint_{C_R}\frac{F'(z)}{F(z)}\,dz
  =\sum_{z\in B_R}\divi_F^{+}(z),
  \qquad
  \frac{1}{2\pi i}\oint_{C_R}\frac{G'(z)}{G(z)}\,dz
  =\sum_{z\in B_R}\divi_G^{+}(z).
\end{equation}
Combining \eqref{eq:disk-applied}, \eqref{eq:bridge-applied} and
\eqref{eq:div-FG} yields
\begin{equation}\label{eq:positive-equality}
  \sum_{z\in B_R}D^{+}(z)
  =\sum_{z\in B_R}\divi_F^{+}(z)
  =\sum_{z\in B_R}\divi_G^{+}(z)
  =\sum_{z\in B_R}(D')^{+}(z).
\end{equation}
Since $D^{+}(z)=\max(0,\ord_z(f))$ and $(D')^{+}(z)=\max(0,\ord_z(f+g))$, this is
\eqref{eq:conclusion}.
\end{proof}

\begin{corollary}[Zero counts]\label{cor:zero-counts-A}
Under the hypotheses of Theorem~\ref{thm:main}, $f$ and $f+g$ have the same number of
zeros in $B_R$, counted with multiplicity.
\end{corollary}

\section{Second proof: the principal logarithm and the argument principle}\label{sec:proofB}

The second proof uses the same pole-clearing construction, but replaces the homotopy and
the bridge by two facts: a principal-logarithm lemma and the argument principle.

\subsection{The principal logarithm}

\begin{lemma}[Zero winding for positive-real-part boundary maps]\label{lem:principal-log}
Let $R>0$, and let $F:\C\to\C$ be analytic at every point of $C_R$.  Assume
\begin{equation}\label{eq:re-positive}
  \Rea F(z)>0
  \qquad\text{for every } z\in C_R.
\end{equation}
Then
\begin{equation}\label{eq:principal-log-conclusion}
  \oint_{C_R}\frac{F'(z)}{F(z)}\,dz=0.
\end{equation}
\end{lemma}

\begin{proof}
The circle $C_R$ is compact, and $F$ is analytic in a neighbourhood of each of its
points; finitely many of these neighbourhoods cover $C_R$, so $F$ is analytic on an open
neighbourhood $U$ of $C_R$.  The function $\Rea F$ is continuous on $U$ and strictly
positive on $C_R$.  By compactness, there is $\varepsilon>0$ such that
\begin{equation}\label{eq:annulus}
  A=\{z\in\C:R-\varepsilon<\abs{z}<R+\varepsilon\}\subseteq U
  \qquad\text{and}\qquad
  \Rea F(z)>0\ \text{for } z\in A.
\end{equation}
In particular, $F$ is nonzero on $A$.

The principal branch of the logarithm
\begin{equation}\label{eq:Log}
  \Log(w)=\log\abs{w}+i\arg w,
  \qquad -\pi<\arg w<\pi,
\end{equation}
is holomorphic on $\C\setminus(-\infty,0]$, which contains the right half-plane
$\{\Rea w>0\}$.  Hence $L=\Log\circ F$ is holomorphic on $A$, and the chain rule gives
\begin{equation}\label{eq:L-derivative}
  L'(z)=\frac{F'(z)}{F(z)}
  \qquad\text{for } z\in A.
\end{equation}
Parametrize the circle by $\gamma(\theta)=Re^{i\theta}$, $0\le\theta\le2\pi$.  The
composition $L\circ\gamma$ is continuously differentiable on $[0,2\pi]$, and
\begin{equation}\label{eq:chain}
  (L\circ\gamma)'(\theta)
  =\gamma'(\theta)\,\frac{F'(\gamma(\theta))}{F(\gamma(\theta))}.
\end{equation}
Since $\gamma(2\pi)=\gamma(0)=R$ and $L$ is single-valued on $A$,
\begin{equation}\label{eq:L-periodic}
  L(\gamma(2\pi))=L(\gamma(0)).
\end{equation}
Therefore, by the fundamental theorem of calculus,
\begin{equation}\label{eq:principal-log-computation}
\begin{split}
  \oint_{C_R}\frac{F'(z)}{F(z)}\,dz
  &=\int_0^{2\pi}\gamma'(\theta)\frac{F'(\gamma(\theta))}{F(\gamma(\theta))}\,d\theta\\
  &=\int_0^{2\pi}(L\circ\gamma)'(\theta)\,d\theta
  =L(\gamma(2\pi))-L(\gamma(0))=0.
\end{split}
\end{equation}
This is \eqref{eq:principal-log-conclusion}.
\end{proof}

\begin{remark}\label{rem:winding}
The integral in \eqref{eq:principal-log-conclusion} is the winding number of the closed
curve $F\circ\gamma$ around $0$.  The proof shows that the image of $F\circ\gamma$ lies
in the right half-plane, which is simply connected and does not contain $0$; the winding
number is therefore zero.  The principal logarithm makes the same statement without
introducing a winding-number theory.
\end{remark}

\subsection{The analytic argument principle}

\begin{theorem}[Analytic argument principle]\label{thm:analytic-ap}
Let $R>0$, let $H$ be holomorphic on a neighbourhood of $B_R$, and assume $H(z)\neq0$
for every $z\in C_R$.  Then
\begin{equation}\label{eq:analytic-ap}
  \frac{1}{2\pi i}\oint_{C_R}\frac{H'(z)}{H(z)}\,dz
  \;=\;
  \sum_{z\in B_R}\max\bigl(0,\ord_z(H)\bigr).
\end{equation}
\end{theorem}

\begin{proof}
This is Lemma~\ref{lem:bridge}.  The proof there uses the preparation polynomial and
Cauchy's theorem, and does not invoke the principal logarithm.
\end{proof}

\subsection{The meromorphic argument principle}

\begin{theorem}[Meromorphic argument principle]\label{thm:meromorphic-ap}
Let $R>0$, let $F$ be meromorphic on a neighbourhood of $B_R$, and assume that $F$ is
analytic and nonzero at every point of $C_R$.  Then
\begin{equation}\label{eq:meromorphic-ap}
  \frac{1}{2\pi i}\oint_{C_R}\frac{F'(z)}{F(z)}\,dz
  \;=\;
  \sum_{z\in B_R}\divi_F^{B_R}(z).
\end{equation}
\end{theorem}

\begin{proof}
The zeros and poles of $F$ in $B_R$ are finite, by the same compactness and identity
argument as before; none lies on $C_R$ by hypothesis.  Let
$d_a=\ord_a(F)\in\Z\setminus\{0\}$ for $a$ in the finite set $S$ of zeros and poles in
$B_R$.  Define the rational function
\begin{equation}\label{eq:Q-full}
  Q(z)=\prod_{a\in S}(z-a)^{d_a},
\end{equation}
with the convention $(z-a)^{-m}=1/(z-a)^m$ for $d_a=-m<0$.  Then $Q$ has divisor $d_a$
at each $a\in S$ and no other zeros or poles; in particular, $Q$ is analytic and nonzero
on $C_R$.

Set $H=F/Q$.  At each $a\in S$, the order of $H$ is $d_a-d_a=0$, so $H$ has a removable
singularity there; at every other point of $B_R$, $F$ is analytic and nonzero and $Q$ is
analytic and nonzero, so $H$ is analytic and nonzero.  Extending across the removable
singularities gives a function $H$, holomorphic and zero-free on a neighbourhood of
$B_R$.  On $C_R$,
\begin{equation}\label{eq:F-QH}
  F=Q\,H,
  \qquad
  \frac{F'}{F}=\frac{Q'}{Q}+\frac{H'}{H}.
\end{equation}
Since $H$ is holomorphic and zero-free on a neighbourhood of $B_R$, Cauchy's theorem
gives $\oint_{C_R}H'/H=0$.  For the rational factor,
\begin{equation}\label{eq:Q-log}
  \frac{Q'}{Q}=\sum_{a\in S}\frac{d_a}{z-a},
\end{equation}
and for each $a\in S$ we have $\abs{a}<R$, so
\begin{equation}\label{eq:Q-integral}
  \frac{1}{2\pi i}\oint_{C_R}\frac{Q'(z)}{Q(z)}\,dz
  =\sum_{a\in S}d_a
  =\sum_{z\in B_R}\divi_F^{B_R}(z).
\end{equation}
Combining \eqref{eq:F-QH} and \eqref{eq:Q-integral} gives \eqref{eq:meromorphic-ap}.
\end{proof}

\begin{remark}\label{rem:full-divisor}
The factorization in Theorem~\ref{thm:meromorphic-ap} uses the \emph{full} divisor
$d_a=\divi_F^{B_R}(a)$, positive at zeros and negative at poles.  Using only the negative
part and dividing by the resulting polynomial would leave a pole of twice the order at
each pole of $F$; the quotient must clear the zeros and the poles simultaneously.
\end{remark}

\subsection{Assembly of the second proof}

\begin{theorem}[Second proof of Theorem~\ref{thm:main}]\label{thm:proofB}
Under the hypotheses of Theorem~\ref{thm:main}, the equality \eqref{eq:conclusion}
holds.
\end{theorem}

\begin{proof}
Let $Q$, $F$, $G$ and $F_q=G/F$ be as in Section~\ref{sec:pole-clearing}.  By
Lemma~\ref{lem:normal-forms}, $F$ and $G$ are holomorphic on a neighbourhood of $B_R$ and
nonzero on $C_R$.  On the circle, \eqref{eq:values-on-circle} gives
\begin{equation}\label{eq:Fq-ratio}
  F_q(z)=\frac{Q(z)(f(z)+g(z))}{Q(z)f(z)}
  =1+\frac{g(z)}{f(z)}.
\end{equation}
Therefore
\begin{equation}\label{eq:re-computation}
  \Rea F_q(z)
  =1+\Rea\!\left(\frac{g(z)}{f(z)}\right)
  \ge 1-\abs{\frac{g(z)}{f(z)}}
  >0,
\end{equation}
because $\abs{g(z)/f(z)}<1$ by \eqref{eq:bound} and $f(z)\neq0$.  Thus $F_q$ is analytic
and nonzero on a neighbourhood of $C_R$, with positive real part there.
Lemma~\ref{lem:principal-log} gives
\begin{equation}\label{eq:Fq-zero}
  \oint_{C_R}\frac{F_q'(z)}{F_q(z)}\,dz=0.
\end{equation}
On $C_R$, the quotient rule for logarithmic derivatives gives
\begin{equation}\label{eq:log-quotient}
  \frac{F_q'}{F_q}
  =\frac{G'}{G}-\frac{F'}{F}.
\end{equation}
By Lemma~\ref{lem:normal-forms}, $F$ and $G$ are holomorphic on a neighbourhood of
$B_R$ and nonzero on $C_R$, so Theorem~\ref{thm:analytic-ap} applies to both:
\begin{equation}\label{eq:ap-FG}
  \frac{1}{2\pi i}\oint_{C_R}\frac{F'}{F}\,dz
  =\sum_{z\in B_R}\divi_F^{+}(z),
  \qquad
  \frac{1}{2\pi i}\oint_{C_R}\frac{G'}{G}\,dz
  =\sum_{z\in B_R}\divi_G^{+}(z).
\end{equation}
Combining \eqref{eq:Fq-zero}, \eqref{eq:log-quotient} and \eqref{eq:ap-FG} yields
\begin{equation}\label{eq:positive-equality-B}
  0
  =\frac{1}{2\pi i}\oint_{C_R}\frac{F_q'}{F_q}\,dz
  =\sum_{z\in B_R}\divi_G^{+}(z)-\sum_{z\in B_R}\divi_F^{+}(z).
\end{equation}
By \eqref{eq:div-FG}, $\divi_F^{+}=D^{+}$ and $\divi_G^{+}=(D')^{+}$, so
\begin{equation}\label{eq:conclusion-proof-B}
  \sum_{z\in B_R}D^{+}(z)=\sum_{z\in B_R}(D')^{+}(z),
\end{equation}
which is \eqref{eq:conclusion}.
\end{proof}

\begin{remark}[The direct route]\label{rem:direct}
Theorem~\ref{thm:meromorphic-ap} gives a shorter proof that bypasses the pole-clearing
construction.  By Lemma~\ref{lem:boundary}, $f$ and $f+g$ are meromorphic on a
neighbourhood of $B_R$ and analytic and nonzero on $C_R$.  The quotient
$F_q=(f+g)/f$ is analytic and nonzero on a neighbourhood of $C_R$, and
\eqref{eq:re-computation} gives $\Rea F_q>0$ there.  Hence
\begin{equation}\label{eq:direct}
  0
  =\frac{1}{2\pi i}\oint_{C_R}\frac{F_q'}{F_q}\,dz
  =\frac{1}{2\pi i}\oint_{C_R}\frac{(f+g)'}{f+g}\,dz
   -\frac{1}{2\pi i}\oint_{C_R}\frac{f'}{f}\,dz.
\end{equation}
Applying Theorem~\ref{thm:meromorphic-ap} to $f$ and to $f+g$ gives
\begin{equation}\label{eq:direct-divisors}
  0=\sum_{z\in B_R}\divi_{f+g}^{B_R}(z)-\sum_{z\in B_R}\divi_f^{B_R}(z).
\end{equation}
Since $g$ is analytic, the negative parts agree, and therefore the positive parts agree;
this is \eqref{eq:conclusion}.  We keep the pole-cleared assembly as the main proof
because it isolates the analytic argument principle; the direct route is a useful
simplification once the meromorphic argument principle is available.
\end{remark}

\section{The pointwise caveat}\label{sec:caveat}

The statement of Theorem~\ref{thm:main} uses meromorphic normal form, not merely
meromorphy.  The difference is real: the same conclusion with a plain pointwise
meromorphic hypothesis is false.

\begin{proposition}[Pointwise decoupling]\label{prop:counterexample}
There are functions $f,g:\C\to\C$ with $f$ meromorphic on $\C$, $g$ analytic on $\C$, and
$\abs{g(z)}<\abs{f(z)}$ for every $z$ with $\abs{z}=1$, such that
\begin{equation}\label{eq:counterexample-conclusion}
  \sum_{z\in B_1}\max\bigl(0,\ord_z(f)\bigr)
  \;\neq\;
  \sum_{z\in B_1}\max\bigl(0,\ord_z(f+g)\bigr).
\end{equation}
\end{proposition}

\begin{proof}
Set $R=1$ and
\begin{equation}\label{eq:counterexample-fg}
  f(z)=z-1\ \ (z\neq1),\qquad f(1)=\tfrac12,
  \qquad
  g(z)=-(z-1)-\tfrac14(z-1)^2.
\end{equation}
\emph{$f$ is meromorphic.}  At every $x\neq1$, $f$ agrees with the polynomial $z-1$ near
$x$.  At $x=1$, we have $(z-1)f(z)=(z-1)^2$ for $z\neq1$, and both sides vanish at
$z=1$, so $(z-1)f$ is the polynomial $(z-1)^2$; hence $f$ is meromorphic at $1$.
\emph{$g$ is analytic}, being a polynomial.

\emph{The bound holds.}  For $\abs{z}=1$ and $z\neq1$,
\begin{equation}\label{eq:counterexample-bound}
  \abs{g(z)}
  =\abs{z-1}\cdot\abs{1+\tfrac14(z-1)}
  =\abs{z-1}\cdot\frac{\abs{z+3}}{4}
  \le\abs{z-1}
  =\abs{f(z)},
\end{equation}
and $\abs{z+3}=4$ with $\abs{z}=1$ forces $z=1$, so the inequality is strict for
$z\neq1$.  At $z=1$, we have $\abs{g(1)}=0<\tfrac12=\abs{f(1)}$.

\emph{The divisor sums differ.}  On $B_1$ the germ of $f$ vanishes only at $z=1$, where
it is $z-1$, of order $1$; hence the left-hand sum in
\eqref{eq:counterexample-conclusion} is $1$.  On $B_1\setminus\{1\}$ we have
$f(z)+g(z)=-\tfrac14(z-1)^2$, and at $z=1$ the value is
$f(1)+g(1)=\tfrac12$; the germ at $1$ is $-\tfrac14(z-1)^2$, of order $2$, and there is no
other zero in $B_1$.  Hence the right-hand sum is $2$.
\end{proof}

The function $f$ of Proposition~\ref{prop:counterexample} is not in normal form at $1$: it
has positive order there and a nonzero value, which Definition~\ref{def:normal-form}
excludes.  The normal-form hypothesis removes the counterexample at its source.  If $f$
is meromorphic in normal form on $\C$ and $z_0\in C_R$, then either $f$ is analytic at
$z_0$ or $f$ has a pole there; in the first case a zero at $z_0$ forces $f(z_0)=0$, and in
the second case normal form forces $f(z_0)=0$.  Either way the hypothesis
$\abs{g(z_0)}<\abs{f(z_0)}$ fails.  Hence, under normal form, the boundary bound can hold
only when $f$ is analytic and nonzero on the whole circle, which is exactly the
situation in which the classical theorem applies.

\begin{remark}[Value versus germ]\label{rem:value-germ}
The counterexample is elementary, and its mechanism is general.  The hypothesis
$\abs{g(z)}<\abs{f(z)}$ reads the value of a chosen representative of $f$ at $z$, while
the divisor and the order read the germ.  The two readings agree for a meromorphic
function in normal form at a zero, because continuity forces the value $0$, and they
agree at a pole in the only way that makes the inequality meaningful, because normal form
assigns the value $0$.  Without a representative convention, the pointwise hypothesis can
be satisfied at a point where the germ vanishes, while the divisor still counts the zero.
A statement that compares a pointwise value with a germ-determined divisor therefore
needs a hypothesis that pins down the representative.
\end{remark}

\begin{remark}\label{rem:counterexample-source}
In the usual germ-based formulation of complex analysis, a meromorphic function is
determined by its germ and is continuous at its zeros; the pathology above does not
arise.  The counterexample is not a defect of Rouch\'e's theorem; it isolates what a
pointwise formulation must add to be faithful.
\end{remark}

\section{Comparing the two proofs}\label{sec:comparison}

The two proofs share the reduction of the meromorphic case to the analytic one.  Both
construct the pole-clearing polynomial $Q$ from the negative part of the divisor, both
pass to the normal-form representatives $F$ and $G$, and both use the divisor identities
$\divi_F^{B_R}=D^{+}$ and $\divi_G^{B_R}=(D')^{+}$.  They differ in the step that converts
the boundary inequality into an equality of zero counts.

\begin{center}
\small
\begin{tabular}{@{}p{0.28\textwidth}p{0.31\textwidth}p{0.31\textwidth}@{}}
\toprule
 & First proof & Second proof \\
\midrule
Zero-counting step &
Homotopy of $\oint F_t'/F_t$ &
Principal logarithm for $G/F$ \\
Analytic input &
Disk Rouch\'e theorem &
Analytic argument principle \\
Bridge &
Contour integral $=$ positive divisor &
Argument principle \\
Extra output &
Disk Rouch\'e theorem &
Meromorphic argument principle \\
Shared input &
Pole clearing, normal forms, divisor algebra &
Pole clearing, normal forms, divisor algebra \\
\bottomrule
\end{tabular}
\end{center}

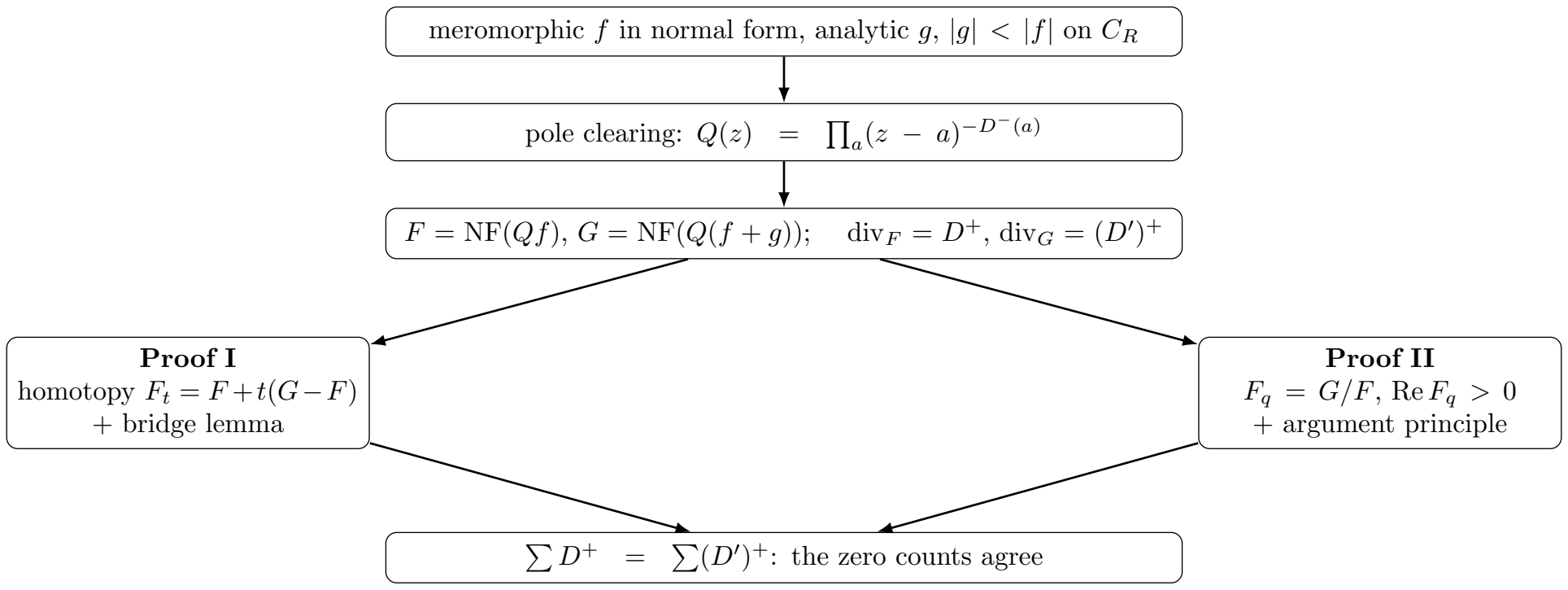
\begin{figure}[htbp]
\centering
\resizebox{\textwidth}{!}{%
\begin{tikzpicture}[
  every node/.style={font=\small},
  box/.style={draw, rounded corners, align=center, inner sep=4pt},
  wide/.style={box, text width=10cm},
  half/.style={box, text width=4.4cm},
  arr/.style={-{Latex[length=2mm]}, thick}
]
\node[wide] (hyp) {meromorphic $f$ in normal form, analytic $g$,
  $\abs{g}<\abs{f}$ on $C_R$};
\node[wide, below=6mm of hyp] (clear) {pole clearing:
  $Q(z)=\prod_{a}(z-a)^{-D^{-}(a)}$};
\node[wide, below=6mm of clear] (fg) {$F=\NF(Qf)$, $G=\NF(Q(f+g))$; \quad
  $\divi_F=D^{+}$, $\divi_G=(D')^{+}$};
\node[half, below left=10mm and 2mm of fg] (A) {\textbf{Proof I}\\
  homotopy $F_t=F+t(G-F)$\\ $+$ bridge lemma};
\node[half, below right=10mm and 2mm of fg] (B) {\textbf{Proof II}\\
  $F_q=G/F$, $\Rea F_q>0$\\ $+$ argument principle};
\node[wide] (end) at ($ (A.south)!0.5!(B.south) + (0,-1.4cm) $)
  {$\sum D^{+}=\sum (D')^{+}$: the zero counts agree};
\draw[arr] (hyp) -- (clear);
\draw[arr] (clear) -- (fg);
\draw[arr] (fg) -- (A);
\draw[arr] (fg) -- (B);
\draw[arr] (A) -- (end);
\draw[arr] (B) -- (end);
\end{tikzpicture}%
}
\caption{The two proof routes.  Both clear the poles with the same polynomial $Q$ and
pass to the normal-form representatives $F$ and $G$.  The first route uses the homotopy
and the contour--divisor bridge; the second uses the principal logarithm and the
argument principle.  Both end at the same divisor equality.}
\label{fig:routes}
\end{figure}

The first proof is self-contained in the sense that it avoids the winding-number theory:
the homotopy shows that the contour integral is constant, and the bridge lemma identifies
the endpoint with the divisor.  The second proof explains the winding-number content
directly: the quotient $G/F$ has positive real part on the circle, so it winds zero times
around $0$, and the argument principle converts the logarithmic derivatives into zero
counts.  The second proof also yields the meromorphic argument principle as a byproduct,
and with it the direct route of Remark~\ref{rem:direct}.

Neither proof is shorter in a meaningful sense.  The first isolates the analytic disk
theorem, which is a useful standalone result; the second isolates the principal logarithm
and the argument principle, which are the concepts that generalize to other settings.  The
shared pole-clearing construction is the technical core of both.

\section{Related results and generalizations}\label{sec:related}

Rouch\'e's theorem is a corollary of the argument principle, and the literature contains
many variants and generalizations.  This section gives a selective map, with references
to standard treatments; it is not a complete bibliography.

\subsection{The argument principle and the zero--pole count}

The general statement is the argument principle: for a meromorphic $F$ with no zeros or
poles on a closed contour,
\begin{equation}\label{eq:argument-principle}
  \frac{1}{2\pi i}\oint \frac{F'}{F}\,dz
  =\text{zeros}-\text{poles},
\end{equation}
counted with multiplicity.  The zero-count form of Rouch\'e's theorem follows by applying
\eqref{eq:argument-principle} to $F=(f+g)/f$ and observing that the pole contributions
cancel.  Standard treatments are in Conway \cite{conway1978}, Ahlfors \cite{ahlfors1979},
Rudin \cite{rudin1987}, and Titchmarsh \cite{titchmarsh1939}.  The meromorphic form of
Rouch\'e's theorem is the version in which $f$ may have poles; the zero counts agree
because $f$ and $f+g$ share their poles.

\subsection{Several complex variables}

There are Rouch\'e-type theorems for holomorphic mappings $f,g:\Omega\subset\C^n\to\C^n$.
The winding number is replaced by the topological degree, and the zero count becomes a
multiplicity or degree count.  The analytic background is in H\"ormander
\cite{hormander1990}; the degree-theoretic machinery is in Lloyd \cite{lloyd1978}.  The
one-variable theorem is the case $n=1$.

\subsection{Operator-valued and matrix-polynomial versions}

For analytic functions with values in a Banach algebra or in the bounded operators on a
Banach space, the argument principle and Rouch\'e-type theorems are used to count
eigenvalues and to localize spectra; see Gohberg--Krein \cite{gohbergkrein1969}.  For
matrix polynomials, the relevant version counts eigenvalues and is treated in
Gohberg--Lancaster--Rodman \cite{gohberg1982}.  In these settings the scalar divisor is
replaced by a spectral divisor, and the contour integral by a operator-valued integral.

\subsection{Harmonic and quasiregular mappings}

Rouch\'e-type theorems also exist for harmonic and quasiregular mappings, where the
argument principle is more delicate because zeros can have infinite order and the
Jacobian can vanish.  The function theory of harmonic mappings in the plane is developed
in Duren \cite{duren2004}; the Rouch\'e-type results in that setting require additional
hypotheses on the boundary behavior.  The one-variable holomorphic theorem is the model
case.

\subsection{Non-Archimedean analysis}

Over a non-Archimedean field, the argument principle takes a different form, but
Rouch\'e-type theorems for power series and rigid analytic functions are standard tools
in $p$-adic analysis; see Robert \cite{robert2000}.

\subsection{Riemann surfaces}

On a compact Riemann surface, the argument principle and Rouch\'e's theorem are stated in
terms of divisors and meromorphic functions; see Forster \cite{forster1981}.  The
one-variable disk theorem is the local model, and the global statement counts zeros and
poles with the same divisor bookkeeping.

\subsection{Control theory}

The Nyquist stability criterion is the argument principle applied to a return ratio; the
number of encirclements of the critical point counts unstable poles.  Rouch\'e-type
arguments are used to compare the zeros of a nominal and a perturbed characteristic
function; see Nyquist \cite{nyquist1932} for the original criterion.

\subsection{Statistical mechanics}

Rouch\'e-type arguments appear in the Lee--Yang theory of phase transitions.  The
Lee--Yang circle theorem locates the zeros of the partition function on a circle or an
arc, and Rouch\'e-type comparisons are used to control the zeros under perturbations;
see Lee--Yang \cite{leeyang1952} and Asano \cite{asano1970}.  The zero-count form of
Rouch\'e's theorem is the one-variable prototype of these arguments.

\subsection{Numerical homotopy and random polynomials}

In numerical algebraic geometry, homotopy continuation follows the zeros of a family
$f_t=f+t(g-f)$ from $t=0$ to $t=1$; the boundary inequality is exactly the condition that
no zero crosses the contour, so the zero count is preserved.  This is the algorithmic
content of the homotopy proof of Theorem~\ref{thm:disk}; see Sommese--Wampler
\cite{sommese2005}.  Rouch\'e-type comparisons are also used to locate the zeros of
random polynomials.

\subsection{Other settings}

There are further analogues for slice regular functions in quaternionic analysis, for the
numerical range of matrices, and for various classes of analytic functions with
operator-valued or nonlinear dependence on the spectral parameter.  The common pattern is
that a boundary domination condition forces the relevant zero or spectral count to be
locally constant.

\section{Conclusion}\label{sec:conclusion}

The meromorphic zero-count form of Rouch\'e's theorem is a natural extension of the
classical theorem: the positive part of the divisor counts the zeros, the negative part
records the poles, and the analyticity of $g$ makes the pole contributions cancel.  The
two proofs in this paper show the theorem from two angles.  The homotopy proof isolates
the analytic disk theorem and the contour--divisor bridge; the argument-principle proof
isolates the principal logarithm and the general zero--pole count.  Both use the same
pole-clearing construction, and both are elementary.

The pointwise caveat is the expository lesson.  A theorem whose hypothesis reads values
and whose conclusion reads a germ-determined divisor needs a representative convention;
normal form is the natural one.  Without it, the pointwise statement is false, while the
germ-based theorem remains true.  The distinction is easy to miss in informal prose and
worth stating explicitly.

Finally, Rouch\'e's theorem is not an isolated fact but the one-variable case of a family
of comparison principles: the argument principle in one and several variables, the
operator-valued and matrix-polynomial arguments, the harmonic and non-Archimedean
analogues, and the applications in control theory, statistical mechanics, and numerical
homotopy.  The two proofs here are a compact introduction to that family.

\end{document}